\documentclass[11pt,letterpaper,reqno]{amsart}
\usepackage[utf8]{inputenc}
\usepackage[finnish,english]{babel}
\usepackage{amsmath,amsfonts,amssymb, amsthm, setspace, mathtools, hyperref, mathrsfs}
\usepackage{fullpage}
\usepackage{xcolor}
\usepackage{extarrows}
\usepackage{tikz}
\usetikzlibrary{babel}
\usepackage{enumitem}
\usepackage{booktabs}

\usepackage{tikz-cd}
\usetikzlibrary{arrows.meta,shadows.blur}

\usepackage{caption, subcaption, overpic}
\usepackage{listings}

\usepackage[
giveninits=true,
maxbibnames=99,
backend=bibtex,
style=alphabetic,
doi=false,
url=false
]{biblatex}
\renewbibmacro{in:}{%
  \ifentrytype{article}
    {}
    {\printtext{\bibstring{in}\intitlepunct}}}
\bibliography{references}

\theoremstyle{plain}
\newtheorem{theorem}{Theorem}[section]

\newtheorem{lemma}[theorem]{Lemma}

\theoremstyle{definition}
\newtheorem{definition}[theorem]{Definition}
\newtheorem{remark}[theorem]{Remark}

\title{Characterization of uniqueness, stability, and reducibility for stiffness tensors in 2D}
\author{Antonio Cocan, Maarten V. de Hoop, Joonas Ilmavirta, \\ Matti Lassas, and Anthony Várilly-Alvarado}
\address{Department of Mathematics and Statistics, University of Jyv\"askyl\"a, P.O. Box 35, FI-40014 University of Jyv\"askyl\"a, Finland}
\email{antonio.r.popgorea@jyu.fi}
\address{Simons Chair in Computational and Applied Mathematics and Earth Science, Rice University, 6100 S.\ Main St., Houston, TX 77005, USA}
\email{mvd2@rice.edu}
\address{Department of Mathematics and Statistics, University of Jyv\"askyl\"a, P.O. Box 35, FI-40014 University of Jyv\"askyl\"a, Finland}
\email{joonas.ilmavirta@jyu.fi}
\address{Department of Mathematics and Statistics, University of Helsinki, P.O. Box 68 (Gustaf H\"allstr\"omin katu 2B) FI-00014, University of Helsinki, Finland}
\email{Matti.Lassas@helsinki.fi}
\address{Department of Mathematics MS 136, Rice University, 6100 S.\ Main St., Houston, TX 77005, USA}
\email{av15@rice.edu}

\subjclass[2020]{Primary 74J25; Secondary 74E10, 14P05, 13P10, 15A72.}
\date{\today}

\newcommand{\R}{\mathbb{R}}

\newcommand{\C}{\mathbb{C}}

\newcommand{\Z}{\mathbb{Z}}
\newcommand{\V}{\mathbb{V}}
\newcommand{\ba}{\mathbf{a}}
\newcommand{\bb}{\mathbf{b}}
\newcommand{\bc}{\mathbf{c}}
\newcommand{\rect}{\mathcal{R}}
\DeclareMathOperator{\rank}{rank}
\newcommand{\abs}[1]{\left\lvert#1\right\rvert}
\newcommand{\eps}{\varepsilon}

\DeclareMathOperator{\GL}{GL}
\DeclareMathOperator{\SO}{SO}

\begin{document}


\begin{abstract} 
We study the recovery of a two-dimensional stiffness tensor from its slowness surface. 
A cubic polynomial characterizes tensors admitting two perpendicular reflection symmetries, known as orthotropic tensors.
For positive-definite tensors, slowness polynomials are squarefree, and reducibility can occur only on the orthotropic locus. 
On the space of all real stiffness tensors, nonuniqueness is confined to that locus, and the Euclidean closure of the nonunique locus is exactly the orthotropic locus. 
We also characterize the rank-deficiency locus of the coefficient map and hence the failure of local Lipschitz stability. 
Consequently, every oblique (non-orthotropic) positive-definite tensor has an irreducible slowness polynomial and is uniquely and locally stably determined by its slowness surface, with stability measured in a polynomial coefficient space.
\end{abstract}

\maketitle

\section{Introduction}
\label{sec:introduction}

The leading-order behavior of an elastic material is described by its (density-normalized) stiffness tensor~$\ba$.
Such a tensor determines a slowness surface~$\Sigma_\ba$, which encodes the kinematics of how fast all different wave types (polarizations) propagate in all directions.
Unpolarized kinematic measurements determine~$\Sigma_\ba$, but is this information enough to determine~$\ba$?
If so, is one polarization enough or do you need to measure them all?

It was shown in~\cite{tonyjoonas2023} that in two dimensions~$\Sigma_\ba$ generically determines~$\ba$ and that generically one polarization branch of~$\Sigma_\ba$ determines the whole~$\Sigma_\ba$.
These desired properties being generic means that they hold in a (Zariski) dense open set.
But when exactly do they fail?
Is there an explicit condition that guarantees both uniqueness and polarization coupling?

In this paper, we describe exactly the locus of stiffness tensors for which these properties hold.
We also add the property of (local) stability to the list and provide full classification.
The pivotal feature is the classical notion of obliqueness, which is easy to check.
Our main message is this diagram:

\definecolor{DiagramNavy}{HTML}{18324A}
\definecolor{DiagramBlue}{HTML}{1F6F8B}
\definecolor{DiagramGold}{HTML}{D9971E}
\definecolor{DiagramRed}{HTML}{B84A3A}
\definecolor{DiagramCream}{HTML}{FFF9EE}

\tikzset{
diagram hypothesis/.style={
  draw=DiagramNavy,
  fill=DiagramNavy!7,
  text=black,
  rounded corners=3pt,
  line width=1pt,
  inner xsep=1em,       
  inner ysep=.65em,     
  blur shadow={shadow blur steps=5, shadow opacity=.18}
},
diagram conclusion/.style={
  draw=#1,
  fill=#1!7,
  text=black,
  rounded corners=3pt,
  line width=1pt,
  inner xsep=1em,       
  inner ysep=.65em,     
  blur shadow={shadow blur steps=5, shadow opacity=.14}
},
    diagram arrow/.style={
  draw=#1,
  line width=.8pt
},
    theorem label/.style={
      fill=white,
      fill opacity=.94,
      text opacity=1,
      inner xsep=4pt,
      inner ysep=2pt,
      rounded corners=2pt,
      font=\small\bfseries,
      yshift=3pt
    }
}

\newcommand{\diagramblob}[2]{%
  \begin{gathered}
    \text{\bfseries #1}\\[.25em]
    \displaystyle #2
  \end{gathered}%
}

\small{
\begin{equation}
\label{diagram:intro}
\begin{tikzcd}[
  column sep=8em,
  row sep=1.3em,
  ampersand replacement=\&
]
\&
|[diagram conclusion=DiagramNavy]|
\diagramblob{UNIQUENESS}{
  \Sigma_{\ba}=\Sigma_{\bb}\implies\ba=\bb
}
\\
|[diagram hypothesis]|
\diagramblob{\(\ba\) IS OBLIQUE}{
  \rect(\ba)\neq 0
}
\arrow[
  ru,
  Rightarrow,
  diagram arrow=DiagramNavy,
  "\text{\rmfamily Theorem~\ref*{th:nonuniqueness_implies_rectangular}}"
    {theorem label, sloped}
]
\arrow[
  r,
  Rightarrow,
  diagram arrow=DiagramNavy,
  "\text{\rmfamily Theorem~\ref*{th:instability}}"
    {theorem label, sloped}
]
\arrow[
  rd,
  Rightarrow,
  diagram arrow=DiagramNavy,
  "\text{\rmfamily Theorem~\ref*{th:characterization_of_elastic_reducibility}}"
    {theorem label, sloped}
]
\&
|[diagram conclusion=DiagramNavy]|
\diagramblob{STABILITY}{
  \Sigma_{\ba}\approx\Sigma_{\bb}
  \implies\ba\approx\bb
}
\\
\&
|[diagram conclusion=DiagramNavy]|
\diagramblob{IRREDUCIBILITY}{
  \text{``polarization coupling''}
}
\end{tikzcd}
\end{equation}
}

One may reasonably ask whether the obliqueness condition is optimal for this purpose.
The answer is ``yes, up to closure''; the non-oblique (orthotropic) locus and the non-unique locus have the same closure by Theorem~\ref{th:nonuniqueness_implies_rectangular}.
Therefore, there is no better simple polynomial condition.

A material being orthotropic means that it has the symmetry group of a rectangle. It was shown in~\cite[(4.4)]{Blinowski_Ostrowska-Maciejewska_Rychlewski_1996} that this property is equivalent to the vanishing of a degree 3 polynomial~$\rect({\ba})$ in the entries of the stiffness tensor. We give a streamlined proof of this result in Theorem~\ref{th:equivalence_of_stiffness_tensor_to_be_rectangular} \\

The generic results of~\cite{tonyjoonas2023} may feel unsatisfying when one is working with a specific collection of stiffness tensors.
Our message in~\eqref{diagram:intro} is that a simple test allows us to determine whether we can solve three inverse problems in any particular case or family of cases: simply evaluate~$\rect({\ba})$; see~\eqref{eq:rectangular_polynomial}.

If one is given a slowness surface~$\Sigma_\ba$ exactly, finding the set of all stiffness tensors that could have given rise to it, however many there may be, is a straightforward computation: compute an elimination ideal using Gröbner bases.
Our classification gives a concrete a priori certificate for when this computation will lead to a unique solution.
Stability also adds credence to the conclusion in that small errors in the measurement of~$\Sigma_\ba$ will only lead to a small error in the conclusion~$\ba$.
We will discuss the exact nature of errors below.

\subsection{Main Results}
\label{sec:main_results}

In two-dimensional linear elasticity, the force returning a material strained from a state of equilibrium depends linearly on the displacement experienced. Both displacement (strain) and the restoring force (stress) are modeled using symmetric $2\times 2$ matrices.  The \emph{stiffness tensor} of a material at a point $x\in \R^2$ is the linear map $\bc \colon \R^{2\times 2} \to \R^{2\times 2}$ mapping strain $\eps \in \R^{2\times 2}$ to stress $\sigma \in \R^{2\times 2}$. In components, this gives
\begin{equation}
\sigma_{ij} = \sum_{k,l=1}^n c_{ijkl} \eps_{kl}.
\end{equation}
Symmetry of~$\eps$ and~$\sigma$ forces $c_{ijkl} = c_{jikl} = c_{ijlk}$ (minor symmetry) and angular momentum considerations force $c_{ijkl} = c_{klij}$ (major symmetry). Scaling by the density $\rho = \rho(x)$ leads to the \emph{reduced stiffness tensor} $\ba\colon \R^{2\times 2} \to \R^{2\times 2}$, whose components are $a_{ijkl} \coloneqq \rho^{-1}c_{ijkl}$. Although a matrix for~$\ba$ contains~$16$ entries, the major and minor symmetries reduce the number of parameters to~$6$. In this case, we condense the indices using the \emph{Voigt notation}
$11\leadsto1$,
$22\leadsto2$,
$12\leadsto3$,
in which the stiffness tensor elements become
\begin{equation}
\begin{aligned}
    a_{11} &\coloneqq a_{1111}, & a_{13} &\coloneqq a_{1112} = a_{1121} = a_{1211} = a_{2111}, \\
    a_{22} &\coloneqq a_{2222}, & a_{23} &\coloneqq a_{2212} = a_{2221} = a_{1222} = a_{2122}, \\
    a_{12} &\coloneqq a_{1122} = a_{2211}, & a_{33} &\coloneqq a_{1212} = a_{2112} = a_{1221} = a_{2121}.
\end{aligned}
\end{equation}
We then write a stiffness tensor either as the vector $\ba = (a_{11}, a_{12}, a_{13}, a_{22}, a_{23}, a_{33}) \in \R^6$, or as the matrix
\begin{equation}
    \ba = \begin{pmatrix}
        a_{11} & a_{12} & a_{13} \\
        a_{12} & a_{22} & a_{23} \\
        a_{13} & a_{23} & a_{33}
    \end{pmatrix}.
\end{equation}
Physically relevant stiffness tensors are those for which this matrix representation is positive definite. 
This condition implies, in particular, that the determinant
\begin{equation}
\label{eq:determinant_stiffness_tensor}
    \det(\ba) = a_{11}a_{22}a_{33} - a_{11}a_{23}^2 - a_{12}^2a_{33} + 2a_{12}a_{13}a_{23} - a_{13}^2a_{22}
\end{equation}
does not vanish.
This is an algebraically convenient condition that will play a prominent role in the proofs.

We may thus identify the space~$E(2)$ of (not necessarily positive definite) stiffness tensors with the above symmetries with~$\R^6$.
Within this space we have the open (in Euclidean topology) subset~$E^+(2)\subset E(2)$ of positive definite ones.

We identify a distinguished algebraic locus of stiffness tensors, defined by the \emph{orthotropic polynomial}
\begin{equation}
\label{eq:rectangular_polynomial}
\begin{split}
    \rect(\ba) &= a_{11}^{2}a_{23} - a_{11}a_{12}a_{13} - a_{11}a_{12}a_{23} + a_{11}a_{13}a_{22} - 2a_{11}a_{13}a_{33} - a_{11}a_{22}a_{23} \\
		&- 2a_{11}a_{23}a_{33} + a_{12}a_{13}a_{22} + a_{12}a_{22}a_{23} + 2a_{13}^{3} +
		2a_{13}^{2}a_{23} - a_{13}a_{22}^{2} + 2a_{13}a_{22}a_{33} \\
		&- 2a_{13}a_{23}^{2} + 2a_{22}a_{23}a_{33} - 2a_{23}^{3}
        ,
\end{split}
\end{equation}
that contains all of the nongeneric behavior relevant to the inverse problems we consider. We characterize this locus geometrically and show that reducibility of the slowness surface, nonuniqueness of the stiffness tensor, and failure of the Jacobian to have full column rank can occur only on this orthotropic locus. Moreover, outside a proper exceptional sublocus, orthotropy yields an explicit nonunique partner. Thus, away from the orthotropic locus, the inverse problem is uniquely and stably solvable, and, for positive definite tensors, the associated slowness surface is irreducible.

The physical definition of an orthotropic material is that it has the symmetry of a rectangle, which includes reflections across two orthogonal axes.
If these axes are the coordinate axes, this symmetry amounts to simply $a_{13}=a_{23}=0$.
We prefer to work in a rotation-invariant formulation, so we provide an alternative definition.

\begin{definition}
\label{def:rectangular_stiffness_tensor}
A tensor $\ba \in E(2)$ is called \emph{orthotropic} if $\rect(\ba)=0$; otherwise, it is called \emph{oblique}.
\end{definition}

These definitions are equivalent for physically sensible tensors, as was first shown by Blinowski, Ostrowska--Maciejewska and Rychlewski~\cite{Blinowski_Ostrowska-Maciejewska_Rychlewski_1996}.
To state their result in our notation, we must specify what rotating a stiffness tensor means.

The space~$E(2)$ is the symmetric tensor square of the symmetric tensor square of~$\R^2$.
Therefore, it inherits a natural action of~$\SO(2)$ from its tautological action on~$\R^2$.
Given a stiffness tensors $\ba \in \R^6$ and an element $R \in \SO(2)$ we write $\bb := R^*\ba$ for this induced action.
Physically, it corresponds to re-expressing the components of a stiffness tensor in a new, rotated, system of coordinates.

\begin{theorem}[{\cite[(4.4)]{Blinowski_Ostrowska-Maciejewska_Rychlewski_1996}}]
\label{th:equivalence_of_stiffness_tensor_to_be_rectangular}
A (real) stiffness tensor $\ba \in E(2)$ is orthotropic if and only if there are coordinates such that, up to rotation, we have $a_{13} = a_{23} = 0$.
\end{theorem}

We give a streamlined proof of Theorem~\ref{th:equivalence_of_stiffness_tensor_to_be_rectangular} in~\S\ref{ss:orthotropy_characterization}, which we hope readers will find enlightening. \\

The \emph{slowness polynomial} associated to~$\ba$ is given by
\begin{equation}
\label{eq:general_slowness_polynomial_in_dimension_two}
	\begin{split}
		P_{\ba}(x, y) &= (a_{11}a_{33} - a_{13}^{2})x^{4} + (2a_{11}a_{23} - 2a_{13}a_{12})x^{3}y\\
        &+ (a_{11}a_{22} + 2a_{13} a_{23} - a_{12}^{2} - 2a_{12}a_{33})x^{2}y^{2}\\
        &- (a_{11} + a_{33})x^{2} + (2a_{13}a_{22} - 2a_{23}a_{12}) xy^{3} \\
        &- (2a_{13} + 2a_{23}) xy + (a_{33} a_{22} - a_{23}^{2})y^{4} \\
		&- (a_{33} + a_{22})y^{2} + 1 \in \R[x, y].
	\end{split}
\end{equation}
The \emph{slowness surface} $\Sigma_\ba=\V(P_\ba)$ is the vanishing set of the slowness polynomial.
In general, for a single polynomial or a set of polynomials, we denote their vanishing set by~$\V(\dots)$.

In many situations only a subset of the slowness surface can be measured.
For example, only the innermost branch (the quasi-pressure sheet) is guaranteed to be convex and thus correspond to a well-behaved global concept of distance; cf.~\cite{finsler-bdf,elastic-geometry}.
Therefore, it is very useful if any small subset of the slowness surface determines the whole surface.
This happens when the surface is irreducible, and the extension procedure is taking Zariski closure.

\begin{theorem}
\label{th:factor-types}

Let $\ba\in E^+(2)$.
If the slowness polynomial factorizes as $P_\ba(x,y)=g(x,y)h(x,y)$ for non-constant polynomials $g,h\in\C[x,y]$, then the coefficients of~$g$ and~$h$ can be chosen real and both have degree~$2$ and are irreducible over~$\R$.
The factors~$g$ and~$h$ satisfy one of the two symmetry conditions:
\begin{enumerate}[leftmargin=*]
\item $g(x,y)=g(-x,-y)$ and $h(x,y)=h(-x,-y)$,
\smallskip
\item $g(x,y)=h(-x,-y)$.
\end{enumerate}
\smallskip
The case $g=h$ is impossible, so~$P_\ba$ is squarefree, and there is a one-to-one correspondence between~$P_\ba$ and~$\Sigma_\ba$.
\end{theorem}

As observed in the proof, the impossibility of odd-degree factors of the slowness polynomial corresponding to a positive definite stiffness tensor holds in all dimensions with the same proof.
The specific degrees and symmetry types depend on the dimension.

The next theorem classifies stiffness tensors by reducibility, and the one after it describes what reducibility can look like.

\begin{theorem}
\label{th:characterization_of_elastic_reducibility}
If $\ba\in E^+(2)$ and~$P_\ba$ is reducible, then~$\ba$ is orthotropic.
\end{theorem}

In Appendix~\ref{app:counter-example}, we give an example of an orthotropic tensor~$\ba$ for which $P_\ba$ is irreducible, showing the converse of Theorem~\ref{th:characterization_of_elastic_reducibility} does not hold.

Let $C = \R^8$ be the space whose points $(c_1,\dots,c_8) \in C$ parametrizing polynomials of the form 
\begin{equation}
	\label{slPol}
	P(x,y) = c_1 x^4 + c_2x^3y +c_3 x^2y^2 + c_4 xy^3 + c_5 y^4 + c_6x^2 + c_7 xy + c_8y^2 + 1.
\end{equation}

Comparing~\eqref{eq:general_slowness_polynomial_in_dimension_two} and~\eqref{slPol}, the map
\begin{equation}
\label{eq:mapping_stiffness_tensor_into_slowness_polynomial}
    \phi \colon E(2) \to C
\end{equation}
from stiffness tensors to slowness polynomials is given by
\begin{equation}
	\label{eq:conditions_to_be_slowness_polynomial}
	\begin{aligned}
		c_{1} &= (a_{11}a_{33} - a_{13}^{2}), & c_5 &= 2(-a_{12}a_{23} + a_{13}a_{22}), \\
		c_{2} &= 2(a_{11}a_{23} - a_{12}a_{13}), & c_6 &= -2(a_{13} + a_{23}), \\
		c_{3} &= (a_{11}a_{22} - a_{12}^{2} - 2a_{12}a_{33} + 2a_{13}a_{23}),\quad & c_7 &= (a_{22}a_{33} - a^{2}_{{23}}), \\
		c_4 &= -(a_{11} + a_{33}), & c_8 &= -(a_{22} + a_{33}).
	\end{aligned}
\end{equation}

We say that~$\phi$ is injective at~$\ba$ if $\phi(\ba)=\phi(\bb)$ implies $\ba=\bb$.
This is exactly the unique recoverability of~$\ba$ from~$P_\ba$.

\begin{theorem}
\label{th:nonuniqueness_implies_rectangular}
If~$\phi$ is not injective at a stiffness tensor $\ba\in E(2)$, then~$\ba$ is orthotropic. Equivalently, if there exists a stiffness tensor $\bb\neq\ba$ such that $\phi(\ba)=\phi(\bb)$, then $\rect(\ba) = 0$.
Furthermore, the complex Zariski closure of the locus in~$E(2)$ where~$\phi$ fails to be injective is exactly~$\V_{\mathbb{C}}(\rect(\ba))$.
\end{theorem}

As stated in Theorem~\ref{th:factor-types}, the slowness surface and slowness polynomial are equivalent data.
Therefore combining Theorems~\ref{th:characterization_of_elastic_reducibility} and~\ref{th:nonuniqueness_implies_rectangular} shows that~$\ba$ is uniquely determined by~$\Sigma_\ba$ when~$\ba$ is not orthotropic.

Two different stiffness tensors are called anomalous companions when they have the same slowness surface.
Such a pair of materials is kinematically equivalent despite being dynamically different.
Injectivity of~$\phi$ is therefore closely tied to existence of anomalous companions.

Theorem~\ref{th:nonuniqueness_implies_rectangular} only classifies the failure of injectivity up to closure.
In appendix~\ref{app:counter-example} we give an orthotropic stiffness tensor that is uniquely determined by its slowness polynomial, showing that the converse of Theorem~\ref{th:nonuniqueness_implies_rectangular} is false.

We now turn to the question of stability.
Our notion of distance of slowness surfaces is an algebraic one, based on the bijective correspondence between the slowness polynomial $P_\ba=\phi(\ba)$ and the slowness surface~$\Sigma_\ba$.
We thus identify~$\Sigma_\ba$ with an element of~$C$, the coefficients of the slowness polynomial.
We take the distance of slowness surfaces to be the Euclidean distance on $\R^8 = C$.
Whether a similar stability estimate holds for a more geometric notion of distance between surfaces remains open.

Local stability at a stiffness tensor~$\ba$ means that there is a radius $r>0$ and a constant $C>0$ so that
\begin{equation}
\label{eq:stability-estimate}
\abs{\ba-\bb}
\leq
C\abs{\phi(\ba)-\phi(\bb)}
\qquad
\text{whenever }\abs{\ba-\bb}<r
.
\end{equation}
This holds for some~$r$ and~$C$ if and only if the Jacobian of~$\phi$ is injective (has rank~$6$) at~$\ba$.

To state our next theorem, let us define the polynomials
\begin{equation}
    \label{eq:unstableBranch1}
        \begin{aligned}
            g_{1}(\ba) &= a_{11}a_{12} + a_{11}a_{33} - a_{12}a_{33} - 2a_{13}^2 + 2a_{13}a_{23} - a_{33}^{2},  \\
            g_{2}(\ba) &= a_{11}a_{23} + a_{13}a_{22} - a_{13}a_{33} - a_{23}a_{33},  \\
            g_{3}(\ba) &= a_{12}a_{22} -a_{12}a_{33} +2a_{13}a_{23} + a_{22}a_{33} - 2a_{23}^2 - a_{33}^2  \\
        \end{aligned}
    \end{equation}
and
    \begin{equation}
    \label{eq:unstableBranch2}
        \begin{aligned}
            h_{1}(\ba) &= a_{11} - a_{22},  \\
            h_{2}(\ba) &= a_{12} + a_{22},  \\
            h_{3}(\ba) &= a_{13} + a_{23} .
        \end{aligned}    
    \end{equation}

\begin{theorem}
\label{th:instability}
For $\ba\in E(2)$, denote by~$J(\ba)$ the Jacobian of the map~$\phi$ at~$\ba$.
\begin{enumerate}[leftmargin=*]
\item\label{item:thm-instability-general}
If $\ba\in E(2)$, then $\rank(J(\ba))<6$ if and only if $\ba \in \V(g_1, g_2, g_3) \cup \V(h_1, h_2, h_3)$.
\smallskip

\item\label{item:thm-instability-positive}
If $\ba\in E^+(2)$, then $\rank(J(\ba))<6$ if and only if $\ba \in \V(g_1, g_2, g_3)$.
This condition implies that~$\ba$ is orthotropic.
\end{enumerate}
\smallskip

\noindent In particular,~$\Sigma_\ba$ determines~$\ba$ uniquely and stably near any oblique positive definite stiffness tensor.
\end{theorem}

To understand the condition $\ba\in\V(g_1,g_2,g_3)$ more concretely, by Theorem~\ref{th:equivalence_of_stiffness_tensor_to_be_rectangular} without loss of generality we can set $a_{13} = a_{23} = 0$.
Under these assumptions~$g_2(\ba)$ vanishes and~$g_1(\ba)$ and~$g_3(\ba)$ factor, which leads to the conditions $a_{33}+a_{12}=0$ or $a_{11}=a_{22}=a_{33}$.
This is a concrete description of the instability locus when the coordinate axes are the symmetry axes.

For added concreteness, we may also try to quantify the constants~$r$ and~$C$ in~\eqref{eq:stability-estimate} for $\ba\in E^+(2)$.
The polynomials~$g_i$ in~\eqref{eq:unstableBranch1} generate the same ideal in $\R[a_{11},a_{12},a_{13},a_{22},a_{23},a_{33}]$ as the polynomials
\begin{equation}
\begin{split}
p_1&=
2a_{11}a_{23}^2
-a_{12}^2a_{22}
+a_{12}^2a_{33}
-2a_{12}a_{13}a_{23}
-a_{12}a_{22}^2
+2a_{12}a_{23}^2
\\&\quad
+a_{12}a_{33}^2
-2a_{13}a_{23}a_{33}
-a_{22}^2a_{33}
+2a_{22}a_{23}^2
+a_{22}a_{33}^2
-2a_{23}^2a_{33},
\\
p_2&=
a_{11}a_{12}
+a_{11}a_{33}
-a_{12}a_{22}
-2a_{13}^2
-a_{22}a_{33}
+2a_{23}^2,
\\
p_3&=
a_{11}a_{23}
+a_{13}a_{22}
-a_{13}a_{33}
-a_{23}a_{33}.
\end{split}
\end{equation}
Therefore stability is equivalent with at least one of these polynomials not vanishing.
Full rank of the Jacobian~$J(\ba)$ depends on at least one the $6\times6$ minors not vanishing.
Three of these minors are 
\begin{equation}
    m_i:=p_i\det(\ba)
\end{equation}
for $i=1,2,3$.

Suppose~$\ba$ ranges over a compact set $K\subset E^+(2)$.
Then~$\det(\ba)$ satisfies an a priori bound from below, and so $m(\ba)\coloneqq\max(\abs{p_1(\ba)},\abs{p_2(\ba)},\abs{p_3(\ba)})$ gives an explicit lower bound for some minor.
Compactness gives uniform bounds on first and second derivatives of~$\phi$ in~$K$.
Using a quantitative inverse function theorem~\cite[Theorem 3.1]{phien2012} then gives $r\approx m(\ba)$ and $C\approx m(\ba)^{-1}$ with constants depending on~$K$.
We do not work out the exact constants; we just want to point out that explicit estimates are available in terms of the number~$m(\ba)$.
Recall that stability holds if and only if $m(\ba)>0$ by Theorem~\ref{th:instability}.

\subsection{A concrete example: irreducibility, uniqueness, and stability}
\label{sec:concrete_example}

We illustrate the preceding results with the explicit stiffness tensor
\begin{equation}
    \ba = \begin{pmatrix}
        2 & 1 & 1 \\
        1 & 4 & 1 \\
        1 & 1 & 2
    \end{pmatrix}.
\end{equation}
The leading principal minors of~$\ba$ are all positive, so $\ba \in E^+(2)$, and since $\rect(\ba) = 3 \neq 0$, the tensor~$\ba$ is oblique.
Its slowness polynomial~\eqref{eq:general_slowness_polynomial_in_dimension_two} is
\begin{equation}
    \label{eq:concreteExampleOfMainResults}
    P_{\ba} = 5x^{4}
+4x^{3}y
+7x^{2}y^{2}
+4xy^{3}
+7y^{4}
-5x^{2}
-4xy
-6y^{2}
+1.
\end{equation}
By~\eqref{diagram:intro}, this polynomial is irreducible and there is no other stiffness tensor with the same slowness surface or the same slowness polynomial.
If we restrict stiffness tensors to a small enough neighborhood of~$\ba$, any stiffness tensor is uniquely and stably determined by its slowness surface.

\subsection{Related results}
\label{sec:related}

The study of elasticity tensors through symmetry, invariants, and algebraic methods has a long history. A central problem is to determine the symmetry properties of an elasticity tensor independently of the particular coordinate system in which its components are represented. Classical invariant-theoretic approaches address this problem by constructing polynomial quantities that remain unchanged under the action of the orthogonal group. In this direction, Boehler, Kirillov, and Onat~\cite{boehler1994} studied polynomial invariants of the elasticity tensor and their role in the characterization of elastic materials.

More recently, symmetry classes of constitutive tensors have been investigated systematically using the representation theory of orthogonal groups. Olive and Auffray~\cite{oliveauffray2014} developed general methods for determining the number and type of symmetry classes of even-order tensors, extending techniques originally developed in the context of elasticity. These results place the classification of elasticity tensors within a broader framework for constitutive tensors in continuum mechanics.

Particularly relevant to the present work is the paper of Olive, Kolev, Desmorat, and Desmorat~\cite{olive2022}, who formulate effective necessary and sufficient conditions for identifying the symmetry class of an elasticity tensor using polynomial covariants. Their work demonstrates that symmetry classes can be characterized by explicit algebraic conditions constructed from the tensor and proves that these classes have a natural algebraic-geometric structure. In particular, their approach replaces the problem of searching over rotations by polynomial conditions on quantities derived from the tensor.

The role of rotations in~\cite{olive2022} is closely related to the geometric characterization developed in the present work. We introduce the orthotropic locus as the zero set of the polynomial~$\rect$ and prove that a two-dimensional stiffness tensor is orthotropic if and only if, after a suitable rotation, it satisfies $a_{13}=a_{23}=0$. Thus, as in the characterization of symmetry classes by polynomial covariants, a geometric property involving the existence of a suitable coordinate system is replaced by an explicit polynomial condition on the components of the stiffness tensor.

There is nevertheless an important distinction between the two problems. The objective of~\cite{olive2022} is to determine the material symmetry class of an elasticity tensor, whereas the orthotropic locus considered here arises from the inverse problem associated with the slowness polynomial. More precisely, we study the forward map and seek to identify the tensors at which irreducibility, injectivity, or stability may fail. Our results show that all of these possible nongeneric phenomena are confined to the orthotropic locus. Thus, while symmetry classes and inverse-problem exceptional loci are both naturally described by algebraic and rotation-invariant structures, they encode different properties of the elasticity tensor.

The reconstruction of elasticity tensors from coordinate-independent information has also been studied in the two-dimensional setting. Auffray and Ropars~\cite{auffrayropars2016} developed an invariant-based reconstruction method for bidimensional elasticity tensors. Their approach reconstructs the tensor from intrinsic quantities rather than directly from its components and simultaneously provides information about the symmetry class and orientation of the material.

The inverse problem considered here differs from invariant-based reconstruction in that the data are encoded by the slowness polynomial, whose coefficients are nonlinear functions of the stiffness tensor. Consequently, the main questions concern the structure of the fibers of the map~$\phi$ and the geometry of the exceptional set on which the inverse map can fail to be unique or stable. Our results provide an explicit algebraic answer in dimension two: nonuniqueness and instability can occur only on the orthotropic locus. Moreover, after choosing coordinates in which an orthotropic tensor satisfies $a_{13}=a_{23}=0$, nonuniqueness occurs generically on that locus through an explicit partner tensor producing the same slowness polynomial.

The present results therefore complement existing invariant and covariant approaches to elasticity tensors. Polynomial invariants and covariants have proved effective for describing material symmetries and reconstructing tensors from intrinsic information, while our work identifies a polynomially defined exceptional locus governing the behavior of a nonlinear forward map arising from wave propagation. In this sense, the orthotropic polynomial~$\rect$ plays a role analogous to an algebraic discriminator: it detects the locus on which the generic properties of the inverse problem can break down. Outside this locus, the slowness polynomial is irreducible in the physically relevant setting, the stiffness tensor is uniquely determined by its slowness polynomial, and the forward map has full column rank.

These connections suggest a broader relationship between the algebraic classification of elasticity tensors and inverse problems in anisotropic elasticity.


\subsection*{Methodology Statement}

After completing a preliminary version of the paper, we used LLMs
to audit the paper for mathematical correctness. Notably, two different LLMs pointed out a mistake in our original proof of Theorem~\ref{th:equivalence_of_stiffness_tensor_to_be_rectangular}, and suggested \emph{the same} correct proof, using identical notation dissimilar to our original draft. Tracing their suggested correction led us to the references~\cites{Verchery,Blinowski_Ostrowska-Maciejewska_Rychlewski_1996,Vannucci2018}, and thus to the conclusion that our notion of orthotropy coincides with the classical one. The proof of Theorem~\ref{th:equivalence_of_stiffness_tensor_to_be_rectangular} is our human understanding and distillation of the LLMs' proof. Table~\ref{ta:symmetry} and the discussion preceding it reflect further interactions with an LLM. Finally, we used an LLM to help with \LaTeX\ code for diagram~\eqref{diagram:intro}.
The paper is human-written.

\subsection*{Acknowledgements}

A.\ Cocan and J.\ Ilmavirta were supported by the Research Council of Finland (Flagship of Advanced Mathematics for Sensing Imaging and Modelling grant 359208; Centre of Excellence of Inverse Modelling and Imaging grant 353092; and other grants 351665, 351656, 358047, 360434) and a Väisälä project grant by the Finnish Academy of Science and Letters. 
M.\ V.\ de Hoop was supported by the Simons Foundation under the MATH + X program, the National Science Foundation under grant DMS-1815143, and the corporate members of the Geo-Mathematical Imaging Group at Rice University. 
M.\ Lassas was partially supported by the ERC Advanced Grant project 101097198 (Inverse PDE) of the European Research Council and the FAME flagship of the Research Council of Finland (grant 359186).  
A.\ V\'arilly-Alvarado was supported by NSF grant DMS-2302231. 
The views and opinions expressed are those of the authors only and do not necessarily reflect those of the funding agencies or the EU.

Computational verifications were done using the \textsc{Magma} computer algebra system~\cite{magma}.

\section{Proofs of main results}

Here we prove the statements of our main results laid out in \S~\ref{sec:main_results}. The symbolic computations necessary for the proofs are done within the computer algebra system \textsc{Magma}. Code files for our computations are provided to ensure replicability. Since computations are sequential, we provide the outputs of each computation in the proofs below for readability purposes.

The proofs in this section assume a higher level of knowledge of algebraic geometry than the statements of results above. 

\subsection{Characterization of Orthotropy}
\label{ss:orthotropy_characterization}
For $\theta \in \R$, write
\[
R_\theta = 
\begin{pmatrix}
    \cos \theta & -\sin\theta \\
    \sin \theta & \cos \theta
\end{pmatrix}.
\]
Recall that the irreducible representations of the real abelian group $\SO(2) = \{R_\theta\}$ are the trivial one $\mathbf{1}$, mapping $R_\theta \mapsto 1 \in \R$, and the two-dimensional representations $W_n \simeq \C$, one for each integer (weight) $n \geq 1$, 
\begin{align*}
    \sigma_n \colon 
    \SO(2) &\longrightarrow \GL(W_n) \simeq \GL_2(\R), \\
    R_{\theta} &\longmapsto R_{n\theta}.
\end{align*}
We know that $E(2) = S^2(S^2 \R^2)$, so the action of $\SO(2)$ on $\R^2$ induces an action of $\SO(2)$ on $E(2)$. Write $R_\theta^*\ba$ for the action of $R_\theta$ on $\ba \in E(2)$. As an $\SO(2)$-representation, $E(2)$ decomposes into isotypic components
\begin{equation}
\label{eq:isotypicdecomposition}
E(2) \simeq \mathbf{1} \oplus \mathbf{1} \oplus W_2 \oplus W_4.
\end{equation}
Let
\begin{equation}
    \label{eq:change_of_basis}
    \begin{aligned}
        T_0&=\tfrac18\big(a_{11}+a_{22}-2a_{12}+4a_{33}\big), &\qquad
        T_1&=\tfrac18\big(a_{11}+a_{22}+2a_{12}\big),\\[.3em]
        z_2&=\tfrac12\big(a_{11}-a_{22}\big)+i\,\big(a_{13}+a_{23}\big),&\qquad
        z_4&=\tfrac18\big(a_{11}+a_{22}-2a_{12}-4a_{33}\big)+\tfrac{i}{2}\big(a_{13}-a_{23}\big).
    \end{aligned}
\end{equation}
Then the map 
\begin{align*}
    E(2) &\longrightarrow \R \times \R \times \C \times \C \\
    \ba &\longmapsto (T_0,T_1,z_2,z_4)
\end{align*}
is an $\R$-linear change of basis realizing the decomposition~\eqref{eq:isotypicdecomposition}, ``diagonalizing'' the $\SO(2)$-action, in the following sense.

\begin{lemma}
    \label{lem:diagonalized_action}
    We have
    \[
        T_0(R_\theta^*\ba)=T_0(\ba),\qquad
        T_1(R_\theta^*\ba)=T_1(\ba),\qquad
        z_2(R_\theta^*\ba)=e^{-2i\theta}z_2(\ba),\qquad
        z_4(R_\theta^*\ba)=e^{-4i\theta}z_4(\ba). \eqno{\qed}
    \]
\end{lemma}

\begin{remark}
The quantities~\eqref{eq:change_of_basis} historically arose in the engineering literature, in the work of Verchery~\cites{Verchery,Vannucci2018}. In this context, a plane elasticity tensor is specified by six \emph{polar parameters}
\begin{equation}
\label{eq:polar_parameters}
T_0,\quad T_1,\quad R_0\ge0,\quad \Phi_0,\quad R_1\ge0,\quad \Phi_1,
\end{equation}
with $T_0$ and $T_1$ as in~\eqref{eq:change_of_basis}, and 
\begin{equation}\label{eq:polardict}
z_4=R_0e^{4i\Phi_0},
\qquad
z_2=4R_1e^{2i\Phi_1}.
\end{equation}
The quantities $R_0$ and $R_1$ are called
\emph{anisotropy moduli}, and $\Phi_0$, $\Phi_1$ are \emph{polar angles}.
\end{remark}

\begin{proof}[Proof of Theorem~\ref{th:equivalence_of_stiffness_tensor_to_be_rectangular}]
Given $\ba \in \R^6$, our task is to prove there exists an $R_\theta \in \SO(2)$ such that $a_{13}(R_\theta^*\ba) = a_{23}(R_\theta^*\ba) = 0$ if and only if $\rect(\ba) = 0$. Now
\begin{equation}
    \label{eq:conditions}
    a_{13}=a_{23}=0
    \iff
    \underbrace{a_{13}+a_{23}=0}_{\textstyle \Im z_2=0}
    \ \text{ and }\
    \underbrace{a_{13}-a_{23}=0}_{\textstyle \Im z_4=0}.
\end{equation}
By Lemma~\ref{lem:diagonalized_action}, we must understand when there exists a $\theta$ such that $\Im\left(e^{-2i\theta}z_2\right) = 0$ and $\Im\left(e^{-4i\theta}z_4\right) = 0$.
The first condition requires $e^{-2i\theta}z_2$ to be real. It can always be solved: write $z_2 = re^{i\psi}$ with $r > 0$ (we handle the case $z_2 = 0$ in short order). We must have $\theta = \frac{\psi}{2} + \frac{\pi n}{2}$ for some $n \in \Z$. The second condition is unaffected by a shift of the form $\theta \mapsto \theta + \frac{\pi n}{2}$, so all solutions to the first condition give the same common value for $\Im\left(e^{-4i\theta}z_4\right)$. Now note that
\begin{equation}
    \Im\left(e^{-4i\theta}z_4\right) = \Im\left(e^{-2i\psi}z_4\right) = \frac{1}{r^2}\Im\left(\bar z_2^2 z_4\right) = -\frac{4}{r^2}\rect(\ba).
\end{equation}
Hence $\theta$ with the required properties exists if and only if $\rect(\ba) = 0$.

There is one final case: if $z_2 = 0$ then automatically $\Im\left(e^{-2i\theta}z_2\right) = 0$, so a $\theta$ exists if and only if $\Im\left(e^{-4i\theta}z_4\right) = 0$, but since $\rect(\ba) = -4\Im\left(\bar z_2^2 z_4\right)$, so we arrive at the same conclusion.
\end{proof}

\begin{remark}
    In our early investigations, we arrived at the polynomial $\rect(\ba)$ using elimination theory and Gr\"obner bases, and called the condition $\rect(\ba) = 0$ ``rectangularity.'' The LLM paper audits we conducted as a matter of due diligence pointed out the connection to the classical engineering literature.
\end{remark}

In terms of the polar parameters~\ref{eq:polar_parameters}, the orthotropic polynomial can be rewritten
\begin{equation}
    \rect(\ba) = -64 R_0R_1^2\sin\left(4(\Phi_0 - \Phi_1)\right)
\end{equation}
Its vanishing set can be (non-algebraically) decomposed as
\[
\V(\rect(\ba)) = \{R_0 = 0\}\cup \{R_1 = 0\}\cup \left\{\sin\left(4(\Phi_0 - \Phi_1)\right) = 0\right\}
\]
In terms of symmetry classes of planar elasticity tensors, this polynomial captures orthotropic tensors, together with their classical degenerations~\cite[\S4]{Blinowski_Ostrowska-Maciejewska_Rychlewski_1996} (see~Table~\ref{ta:symmetry})\\

\begin{table}[htbp]
  \centering
\renewcommand{\arraystretch}{1.3}
\small 
\begin{tabular}{@{}llll@{}}
\toprule
\textbf{Class} & \textbf{Symmetry group} & \textbf{Polar condition} & \textbf{This paper}\\
\midrule
isotropic & $O(2)$ & $R_0=R_1=0$ & $z_2=z_4=0$\\
square (tetragonal) & $D_4$ & $R_1=0$, $R_0\neq0$ & $z_2=0$\\
orthotropic & $D_2$ & $\sin4(\Phi_0-\Phi_1)=0$ & $\rect(\ba)=0$\\
oblique (none) & trivial & none of the above & $\rect(\ba)\neq0$\\
\bottomrule
\end{tabular}
  \caption{Symmetry classes of planar elasticity tensors.}
  \label{ta:symmetry}
\end{table}

\subsection{Proof of Theorem~\ref{th:factor-types}}
Let us abbreviate $P\coloneqq P_\ba$.
Suppose we have a factorization $P=gh$ with non-constant $g,h\in\C[x,y]$.
For a polynomial~$p$, let us denote its degree~$k$ homogenenous part by~$p_k$.
First, we must have $g_0h_0=P_0=1$.
Thus, after possibly normalizing, we may take $g_0=h_0=1$.

Given any $v\in\R^2\setminus\{0\}$, consider the one-variable polynomial $p_v(t)\coloneqq P(tv)$.
(We will briefly use the similarly defined~$g_v$ and~$h_v$ below.)
We denote the Christoffel matrix at~$v$ by $G=\Gamma(v)$ and its characteristic polynomial by~$\chi_G$.
By virtue of~$v$ being non-zero and~$\ba$ being positive definite, $G$~is a positive definite symmetric matrix.
A simple calculation with determinants shows that
\begin{equation}
p_v(t)
=
t^4\chi_G(t^{-2})
.
\end{equation}
By positive definiteness, the two roots of~$\chi_G$ are real and positive.
Therefore the polynomial~$p_v$ has four real roots, two on either side of zero.

The factor~$g$ must therefore have~$\deg(g)$ real roots along every line $t\mapsto tv$.
Due to the constant term being~$1$, the coefficients of~$g_v$ are real.
As this holds for all~$v$, the coefficients of~$g$ are real as claimed.
The same is true for~$h$.

In order to have $\deg(p_v)=4$ for all~$v$, the top degree component~$P_4$ cannot vanish in~$\R^2$ outside the origin.
This~$P_4$ is the product of the top degree components of~$g$ and~$h$, so they cannot vanish either.
This precludes odd degree factors, because real binary forms of odd degree always have a nontrivial real zero.

The only remaining degree possibility is $\deg(g)=\deg(h)=2$ with~$g$ and~$h$ real irreducible.
Because~$P$ has only monomials of degrees~$0$,~$2$, and~$4$, we have
\begin{equation}
0=P_1=g_1+h_1
\end{equation}
and
\begin{equation}
0=P_3=g_1h_2+g_2h_1
=
g_1(h_2-g_2)
.
\end{equation}
We are left with two cases:
\begin{enumerate}[leftmargin=*]
\item $g_1=h_1=0$;
\smallskip

\item $g_1=-h_1\neq0$ and $g_2=h_2$.
\end{enumerate}
\smallskip

\noindent These are exactly the two cases we claimed to have.

We then turn to squarefreeness.
For it to fail we must have $g=h$ in the factorization.
Only the first case above is possible, so $g=1+g_2$ and $P=g^2$.

The \textsc{Magma} computation given in the file `thm1.3-squarefreeness.magma' shows that $P=g^2$ with $g=1+g_2$ can only happen when $\det(\ba)=0$.
Therefore positive definite stiffness tensors give rise to squarefree slowness polynomials.\footnote{We point out that this is false in all higher dimensions. The slowness polynomial of an isotropic stiffness tensor always contains a square. In 2D, inspection of the \textsc{Magma} code also shows that the conclusion is true under the assumption $\det(\ba)\neq0$ but not true for all $\ba\in E(2)$.}

The constant term is always $P_{\ba}(0)=1$.
Now that the slowness polynomial is squarefree and thus its vanishing ideal is reduced, the correspondence between~$P_\ba$ and~$\Sigma_\ba$ is indeed one-to-one.
\qed

\subsection{Proof of Theorem~\ref{th:characterization_of_elastic_reducibility}}
By Theorem~\ref{th:factor-types} a reducible slowness polynomial factors as $P_\ba=gh$ with $\deg(g)=\deg(h)=2$ and there are two cases:
Either
\begin{equation}
    \begin{split}
        g(x,y) &= \alpha_1 x^2 + \alpha_2 xy + \alpha_3 y^2 + 1
        \quad\text{and}\\
        h(x,y) &= \alpha_4 x^2 + \alpha_5 xy + \alpha_6 y^2 + 1
    \end{split}
\end{equation}
or
\begin{equation}
    \begin{split}
        g(x,y) &= \alpha_1 x^2 + \alpha_2 xy + \alpha_3 y^2 + \alpha_4 x + \alpha_5 y + 1
        \quad\text{and}\\
        h(x,y) &= \alpha_1 x^2 + \alpha_2 xy + \alpha_3 y^2 - \alpha_4 x - \alpha_5 y + 1
    \end{split}
\end{equation}
with some real parameters~$\alpha_i$.
We treat the two cases in parallel; the difference in the number of parameters is irrelevant.

We work in the ring
$
A = \C[a_{11}, a_{12}, a_{13}, a_{22}, a_{23}, a_{33}, \alpha_1, \alpha_2, \alpha_3, \alpha_4, \alpha_5, \alpha_6]
$%
.
Here we define the incidence ideal~$I$ corresponding to those $(\ba,\alpha)$ for which $P_\ba-gh=0$; the explicit conditions are found by expanding the product and insisting that all coefficients with respect to~$x$ and~$y$ of $P_\ba-gh$ vanish.

Let us denote $J=\langle\rect(\ba)\rangle\cap\langle\det(\ba)\rangle$.
The claim of the theorem is that $\V(I)\subset\V(J)$.
This follows from the saturation identity
$
I:J^\infty
=
A
$
,
which is verified for both cases by the \textsc{Magma} computation found in `thm1.4-reducibleImpliesRectangular.magma'. \qed

\subsection{Proof of Theorem~\ref{th:nonuniqueness_implies_rectangular}}
The map~$\phi$ is, by definition, non-injective at $\ba\in E(2)$ if and only if there is $\bb\in E(2)$ so that $\phi(\ba)=\phi(\bb)$ but $\ba\neq\bb$.
To study this relationship, we define in the polynomial ring $A = \C[a_{11}, \ldots, a_{33}, b_{11}, \ldots, b_{33}]$ the ideals $I=\langle\phi(\ba)-\phi(\bb)\rangle$ and $J=\langle\ba-\bb\rangle$.

The closure of the locus where injectivity fails is the vanishing set of the saturation ideal $S:=I:J^\infty$.
To get conditions on~$\ba$ alone, we eliminate the variables~$\bb$ to obtain an ideal $E_{\operatorname{elim}} = S \cap \mathbb{C}[\mathbf{a}]$.
As we verify in the \textsc{Magma} file `thm1.5-nonuniqueImpliesRectangular.magma', the radical~$\sqrt{E_{\operatorname{elim}}}$ is generated by~$\rect(\ba)$. \qed

\subsection{Proof of Theorem~\ref{th:instability}}
Claim \ref{item:thm-instability-general}:
The rank is below six if and only if all $6\times6$ minors vanish.
In the ring $A=\C[a_{11},a_{12},a_{13},a_{22},a_{23},a_{33}]$ the minors generate an ideal~$I$.
Let us also denote
$G=\langle g_1,g_2,g_3\rangle$
and
$H=\langle h_1,h_2,h_3\rangle$,
so that the claim is $\V(I)=\V(G)\cup\V(H)$.
The \textsc{Magma} computation in `thm1.6-unstableCharacterization.magma' shows that the primary decomposition of the radical is exactly $\sqrt{I}=G\cap H$, proving the claim.

Claim \ref{item:thm-instability-positive}:
The key observation is that $\V(h_1, h_2, h_3)\cap E^+(2)=\emptyset$.
This is because $\ba\in\V(h_1, h_2, h_3)$ is of the form
\begin{equation}
\begin{pmatrix}
a&-a&b\\
-a&a&-b\\
b&-b&c
\end{pmatrix}
\end{equation}
and the vector $\mathbf{e} := (1,1,0)$ is in its kernel, which precludes positive definiteness.
Therefore for a positive stiffness tensor we have $\rank(J(\ba))<6$ if and only if $\ba\in\V(g_1,g_2,g_3)$.
The second part of the claim follows from $\rect(\ba)\in\langle g_1,g_2,g_3\rangle$, which is verified in the same \textsc{Magma} file.
\qed

\begin{remark}
    The component $\V(h_1,h_2,h_3)$ has an interesting interpretation when rewritten in terms of polar parameters:
    \[
    \V(h_1,h_2,h_3) = \V(2\Re(z_2),4T_1 - \Re(z_2),2\Im(z_2)) = \V(\Re(z_2),\Im(z_2),T_1) = \{z_2 = 0\} \cap \{T_1 = 0\}.
    \]
    These are precisely the planar tensors with square (tetragonal) symmetry whose isotropic invariant $T_1$ vanishes. This description also sheds light on the second claim of the proof: one can show that $\mathbf{e}^t\mathbf{a}\mathbf{e} = 8T_1$. This implies that if $\mathbf{a} \in E^+(2)$, then $T_1 > 0$, so $\V(h_1,h_2,h_2) \cap E^+(2) = \emptyset$.
\end{remark}

\appendix

\section{Examples of orthotropic pathologies}
\label{app:counter-example}

\subsection{Orthotropic but unique}

Consider the positive-definite and orthotropic stiffness tensor
\begin{equation}
    \ba = \begin{pmatrix}
        2 & -1 & 0 \\
        -1 & 3 & 0 \\
        0 & 0 & 1
    \end{pmatrix}.
\end{equation}
Its slowness polynomial~\eqref{eq:general_slowness_polynomial_in_dimension_two} is
\begin{equation}
    P_{\ba}(x,y) = 2x^4 + 7x^2 y^2 -3x^2 + 3y^4 - 4y^2 + 1.
\end{equation}
Take an arbitrary stiffness tensor $\bb\in E(2)$ and suppose that $P_{\ba} = P_{\bb}$.
We will show that $\ba = \bb$.

Comparing coefficients yields the system
\begin{equation}
    \begin{cases}
        b_{11}b_{33} - b_{13}^{2} = 2 \\
		2b_{11}b_{23} - 2b_{13}b_{12} = 0 \\
		b_{11}b_{22} + 2b_{13} b_{23} - b_{12}^{2} - 2b_{12}b_{33} = 7 \\
		b_{11} + b_{33} = 3 \\
		2b_{13}b_{22} - 2b_{23}b_{12} = 0 \\
		2b_{13} + 2b_{23} = 0 \\
		b_{33} b_{22} - b_{23}^{2} = 3 \\
		b_{33} + b_{22} = 4.
    \end{cases}
\end{equation}
Using the three linear equations simplifies the system to
\begin{equation}
    \begin{cases}
        b_{13}(b_{11} + b_{12}) = 0 \\
        b_{13}(1+b_{11} + b_{12}) = 0 \\
		b_{11}^2+b_{11} - 2b_{13}^2 - b_{12}^{2} - 6b_{12}+2b_{11}b_{12} = 7 \\
	    3b_{11}-b_{11}^2 - b_{13}^{2} = 2 \\
		2b_{11}-b_{11}^2-b_{13}^2 = 0.
    \end{cases}
\end{equation}
By the first two equations $b_{13}=0$.
The last two equations then depend only on $b_{11}$, and the only solution is $b_{11}=2$.
The last remaining equation is $(b_{12}+1)^2=0$, so $b_{12}=-1$.
Linear back-substitutions give $\ba=\bb$.

This positive definite orthotropic stiffness tensor~$\ba$ is unique in the fiber of~$\phi$. Hence orthotropy does not imply non-uniqueness.

\subsection{Orthotropic and stable but irreducible and non-unique}

The stiffness tensors
\begin{equation}
    \mathbf{a} = \begin{pmatrix}
        4 & 1 & 0 \\
        1 & 4 & 0 \\
        0 & 0 & 1
    \end{pmatrix}, \qquad \mathbf{b} = \begin{pmatrix}
        4 & -3 & 0 \\
        -3 & 4 & 0 \\
        0 & 0 & 1
    \end{pmatrix}
\end{equation}
are both positive definite and orthotropic.
A simple calculation shows that they have the same irreducible slowness polynomial
\begin{equation}
    P_{\ba}(x,y) = P_{\bb}(x,y) = 4x^4 + 13x^2 y^2 + 4y^4 - 5x^2 - 5y^2 +1,
\end{equation}
so they are anomalous companions.
Invertibility of the Jacobian is easy (if tedious) to check.

\printbibliography

@unpublished{tonyjoonas2023,
    author = {Maarten V. de Hoop and Joonas Ilmavirta and Matti Lassas and Anthony V{\'a}rilly-Alvarado},
    title = {{Reconstruction of generic anisotropic stiffness tensors from partial data around one polarization}},
    month = jul,
    year = {2023},
	url={http://users.jyu.fi/~jojapeil/pub/slowness-ag-1.pdf},
	arxiv = {2307.03312}
}

@article{olive2022,
  author  = {Olive, Marc and Kolev, Boris and Desmorat, Rodrigue and
             Desmorat, Boris},
  title   = {Characterization of the symmetry class of an elasticity tensor
             using polynomial covariants},
  journal = {Mathematics and Mechanics of Solids},
  volume  = {27},
  number  = {1},
  pages   = {144--190},
  year    = {2022},
  doi     = {10.1177/10812865211010885}
}

@article{boehler1994,
  author  = {Boehler, Jean-Pierre and Kirillov, Alexander A. and
             Onat, Ender T.},
  title   = {On the polynomial invariants of the elasticity tensor},
  journal = {Journal of Elasticity},
  volume  = {34},
  pages   = {97--110},
  year    = {1994},
  doi     = {10.1007/BF00041187}
}

@article{oliveauffray2014,
  author  = {Olive, Marc and Auffray, Nicolas},
  title   = {Symmetry classes for even-order tensors},
  journal = {Mathematics and Mechanics of Solids},
  year    = {2014},
  note    = {Available as arXiv:1301.1889}
}

@article{auffrayropars2016,
  author  = {Auffray, Nicolas and Ropars, Pierre},
  title   = {Invariant-based reconstruction of bidimensional elasticity tensors},
  journal = {International Journal of Solids and Structures},
  volume  = {87},
  pages   = {183--193},
  year    = {2016},
  doi     = {10.1016/j.ijsolstr.2016.02.013}
}

@incollection {magma,
    AUTHOR = {Bosma, Wieb and Cannon, John and Playoust, Catherine},
     TITLE = {The {M}agma algebra system. {I}. {T}he user language},
      NOTE = {Computational algebra and number theory (London, 1993)},
   JOURNAL = {J. Symbolic Comput.},
  FJOURNAL = {Journal of Symbolic Computation},
    VOLUME = {24},
      YEAR = {1997},
    NUMBER = {3-4},
     PAGES = {235--265},
      ISSN = {0747-7171,1095-855X},
   MRCLASS = {68Q40},
  MRNUMBER = {1484478},
       DOI = {10.1006/jsco.1996.0125},
       URL = {https://doi-org.ezproxy.rice.edu/10.1006/jsco.1996.0125},
}

@article{finsler-bdf,
	author = {Maarten V. de Hoop and Joonas Ilmavirta and Matti Lassas and Teemu Saksala},
	title = {{Determination of a compact Finsler manifold from its boundary distance map and an inverse problem in elasticity}},
	journal = {Communications in Analysis and Geometry},
	volume = 31,
	issue = 7,
	pages = {1693--1747},
	year = 2023,
	arxiv = {1901.03902},
    gsid = {6019800401652603301},
	doi = {10.4310/CAG.2023.v31.n7.a4}
}

@unpublished{elastic-geometry,
    author = {Joonas Ilmavirta and Pieti Kirkkopelto and Antti Kykk\"{a}nen},
    title = {{Horizontal and Vertical Regularity of Elastic Wave Geometry}},
    year = 2025,
    note = {arXiv:2511.16466}
}

@unpublished{phien2012,
      title={Some quantitative results on Lipschitz inverse and implicit functions theorems}, 
      author={Phan Phien},
      year={2012},
      note={arXiv:1204.4916}
}

@InProceedings{Verchery,
author="Verchery, G.",
editor="Boehler, J.-P.",
title="Les Invariants des Tenseurs d'Ordre 4 du Type de l'{\'E}lasticit{\'e}",
booktitle="Mechanical Behavior of Anisotropic Solids / Comportment M{\'e}chanique des Solides Anisotropes",
year="1982",
publisher="Springer Netherlands",
address="Dordrecht",
pages="93--104",
isbn="978-94-009-6827-1"
}

@Inbook{Vannucci2018,
author="Vannucci, P.",
title="The Polar Formalism",
bookTitle="Anisotropic Elasticity ",
year="2018",
publisher="Springer Singapore",
address="Singapore",
pages="131--244",
isbn="978-981-10-5439-6",
doi="10.1007/978-981-10-5439-6_4",
url="https://doi.org/10.1007/978-981-10-5439-6_4"
}

@article{Blinowski_Ostrowska-Maciejewska_Rychlewski_1996, place={Warsaw, Poland}, title={Two-dimensional Hooke’s tensors - isotropic decomposition, effective symmetry criteria}, volume={48}, url={https://am.ippt.pan.pl/index.php/am/article/view/v48p325}, abstractNote={Any fourth rank plane tensor H obeying the "Hooke’s" symmetries (Hijkl = Hjikl = Hklij) can be split into three parts, behaving differently under the two-dimensional space rotation and belonging to the three different, mutually orthogonal, two-dimensional subspaces remaining stable under the rotation. Such representation leads to a convenient set of functionally independent invariants, vanishing of some of these invariants demarcating the transitions of the tensor to the higher symmetry class. A non-trivial effective condition of orthotropy has been obtained. Some problems concerning the necessary and complete set of measurements of the elastic properties are also encountered.}, number={2}, journal={Archives of Mechanics}, author={Blinowski, A. and Ostrowska-Maciejewska, J. and Rychlewski, J.}, year={1996}, pages={325–345} }

\end{document}